\documentclass{article}
\usepackage[T1]{fontenc}
\usepackage[utf8]{inputenc}
\usepackage{natbib}
\usepackage{hyperref}
\usepackage{amsmath,amssymb,amsthm}
\usepackage{booktabs,array,enumitem}
\usepackage{xcolor}
\usepackage{microtype}
\usepackage{xurl}
\usepackage{needspace}
\usepackage[affil-it]{authblk}
\usepackage[english]{babel}
\newtheorem{theorem}{Theorem}[section]
\newtheorem{lemma}[theorem]{Lemma}
\newtheorem{proposition}[theorem]{Proposition}
\newtheorem{corollary}[theorem]{Corollary}

\newtheorem{remark}[theorem]{Remark}

\newcommand{\Inv}{\operatorname{Inv}}
\newcommand{\Lcal}{\mathcal{L}}

\title{Antipodal paths in generalised Fishburn domains}
\author[1]{Alexander Karpov\footnote{Authors are  listed in alphabetical order}} 
\author[2]{S{\o}ren Riis}
\author[3]{Bei Zhou}
\affil[1]{HSE University, Moscow, Russia}
\affil[2]{Queen Mary University of London}
\affil[3]{Imperial College London}

\date{}
  \begin{document}
  \maketitle
\abstract{%
\unboldmath
An antipodal path is a sequence of $\binom n2$ adjacent swaps taking a linear order to its reversal. We prove that a Condorcet domain on $n\geq3$ alternatives contains at most $\lfloor(n-1)/2\rfloor$ internally vertex-disjoint antipodal paths between a fixed reversed pair. In a generalised Fishburn domain the maximum equals the smaller endpoint degree, or equivalently $\lceil r/2\rceil$, where $r$ counts the constant runs in its median never-condition sequence. The construction combines cyclic reorderings of commuting swaps with a duplication lemma preserving internal disjointness. We enumerate these domains by their maximum packing size and show that its expectation is exactly $n/4$ for $n\geq4$, under the uniform fixed-axis distribution. Writing $p(D)$ for the total number of antipodal paths in a domain $D$, we also prove that $\log p(D)=\frac12n^2\log n+O(n^2)$ uniformly over this family. Using the known identification with type-$A$ Cambrian acyclic domains, we relate the union of generalised Fishburn domains to square permutations and compute their exact average cardinality. Together with known Fishburn maximality in this family, the average formula shows that almost all labelled generalised Fishburn domains have asymptotically maximal cardinality. Finally, we interpret antipodal paths as compatible crossing orders, monotone paths on associahedra, and sequences of flips between polygon triangulations.
}

\maketitle

\section{Introduction}

A Condorcet domain is a set of linear preference orders on which pairwise majority voting is transitive for every odd electorate. Such domains reconcile unrestricted numbers of voters with restrictions on their admissible preferences. Sen's value-restriction theorem characterises them by conditions on triples of alternatives \citep{Sen1966}. The familiar single-peaked domain imposes a common never-last condition on each numerical median. Fishburn's alternating scheme instead alternates the median conditions $2N1$ and $2N3$, where the median is never first and never last, respectively \citep{PF:1996,PF:2002,GR:2008}. Generalised Fishburn domains (GF-domains) allow an arbitrary choice between these two conditions for each interior alternative \citep{karpov2023GF,Slinko2024}.

The GF-domains are exactly the type-$A$ Cambrian acyclic domains, namely
the sets of $c$-singletons in the symmetric group; see
\citet[Chapter~5]{PuppeSlinko2026}. We recall this identification, with
an explicit orientation convention, in
Proposition~\ref{prop:gf-cambrian}. The alternating
Fishburn conditions correspond to bipartite Coxeter elements.

The cardinality of a domain measures the number of admissible preference orders, but does not determine how those orders are connected by small changes. Adjacent transpositions give a natural local notion of change. If a domain contains an order and its reversal, one may ask how many shortest sequences of such changes connect them while staying in the domain, and how many of these sequences can avoid one another's interior vertices. Pseudoline arrangements, rhombus tilings, and median graphs provide related descriptions of the geometry of Condorcet domains \citep{GR:2008,DKK:2012,puppe2019condorcet}; connectivity also enters characterisations of the single-peaked domain \citep{Puppe2018}.

We fix an axis $1<\cdots<n$, write $e=12\cdots n$ and $\bar e=n\cdots21$, and consider paths with exactly $N=\binom n2$ adjacent swaps. We call these \emph{antipodal paths}. Each numerical pair crosses exactly once along such a path. Let $\kappa_D(e,\bar e)$ denote the maximum number of these paths whose only shared vertices are their endpoints. This is a shortest-path packing invariant, not the unrestricted vertex connectivity of the domain graph. It is also distinct from the total number $p(D)$ of antipodal paths. The latter connects reduced decompositions in the symmetric group \citep{Stanley1984} with Condorcet domains and distributive lattices \citep{Monjardet2006}.

In terms of Cambrian lattices, a related chain-packing problem was
studied by Drucker, Garcia, Rumbolt, and Silver \citep{DruckerEtAl2020}.
Silver's theorem \citep[Theorem~5.16 and Section~5.2]{SilverThesis}
determines the maximum number of maximum-length chains in a bipartite
Cambrian lattice that share only their endpoints. Through the
$c$-singleton identification, it can be interpreted as the
Fishburn-domain formula
$\kappa_{D_F}(e,\bar e)=\lfloor(n-1)/2\rfloor$.

Our main result determines $\kappa_D(e,\bar e)$ for every generalised Fishburn domain. If the interior condition sequence has $r$ constant runs, then
\[
\kappa_D(e,\bar e)
=\min\{\deg_D(e),\deg_D(\bar e)\}
=\left\lceil\frac r2\right\rceil.
\]
For every Condorcet domain containing $e,\bar e$ on $n\geq3$ alternatives, the corresponding upper bound is $\lfloor(n-1)/2\rfloor$. Fishburn domains attain it. Within the generalised Fishburn family, the maximising sequences alternate when $n$ is odd; when $n$ is even, one equal adjacent pair is also permitted.

Averaging over the $2^{n-2}$ GF-domains on the fixed labelled axis gives the exact expectation
\[
 \mathbb E\kappa_{D(A)}(e,\bar e)=\frac n4\qquad(n\geq4).
\]

The proof is constructive. We first calculate the two endpoint degrees. For the alternating sequence, we give a self-contained version of the cyclic construction: arrange the adjacent swaps in alternating rounds, read each round cyclically, and exchange two commuting events across each round boundary. Different cyclic starting positions give internally disjoint paths. A duplication lemma then restores repeated conditions: an alternative is replaced by two consecutive copies, and two deletion projections certify disjointness of the lifted paths. Compressing each constant run to one representative reduces the general case to the alternating one.

The Cambrian correspondence also makes Fishburn's cardinality maximality
within the GF family a known consequence of \citet{LabbeLange2020};
see Corollary~\ref{cor:gf-cardinality-maximum}.

On a fixed labelled axis, the union of all GF-domains is the class of square permutations. A weighted count of this union gives the exact average GF cardinality in Proposition~\ref{prop:gf-average-cardinality}. Combining this formula with the known maximum shows that the proportion of GF-domains whose cardinality is at least $(1-\varepsilon)$ times the maximum tends to one, for every fixed $\varepsilon>0$.

Fishburn's scheme also has a finite
size-extremal property in a broader class: for $n\leq10$, the Fishburn
domain has maximum cardinality among peak-pit Condorcet domains of
maximal width. This follows computationally from Rote's exhaustive
cutpath statistics \citep{RoteData2025}, together with the fact
that every domain in this class embeds into a tiling domain whose
orders correspond bijectively to cutpaths \citep{DKK:2012}.
The restriction to this class matters: on eight alternatives the largest
unrestricted Condorcet domain has $224$ orders, whereas the Fishburn
domain has $222$ \citep{8Alternatives}.

Fishburn domains do not, however, maximise cardinality for all $n$, even among peak-pit domains of maximal width.
The constructions of \citet[Theorem~5]{karpov_slinko_a} give, for every sufficiently large $n$, such domains with more than $2.0767^n$ orders, eventually exceeding the Fishburn cardinality $F_n\sim n2^{n-3}$. Larger-domain constructions and their growth rates have been studied further
\citep{setalternating,KarpovEtAl2026}.

Our path-packing theorem gives a different extremal property, valid for every $n\geq3$.

For total path counts, we further prove the uniform estimate
\[
\log p(D)=\frac12n^2\log n+O(n^2)
\]
for all generalised Fishburn domains. Its proof assigns crossing events to at most $2n-3$ occupied levels, within which arbitrary reorderings give valid paths.

The Cambrian correspondence also gives a geometric interpretation. For the compatible realisations described by \citet{LangePilaud2018}, GF orders are the common vertices of a permutahedron and an associahedron. Antipodal paths become strictly monotone edge paths between their extreme vertices, with every intermediate vertex still in this common set. Equivalently, they are sequences of oriented diagonal flips between polygon triangulations whose internal spines are directed paths. We discuss these interpretations in the conclusion.

Section~\ref{sec:1} introduces notation, the crossing-event criterion, and the connections with Cambrian domains and square permutations. Section~\ref{sec:2} proves the universal path-packing bound. Section~\ref{sec:3} gives the lifting constructions, the Fishburn theorem, and the general GF result. Section~\ref{sec:counting} treats total path counts and their uniform growth. Section~\ref{sec:4} concludes with combinatorial and geometric interpretations.

\section{Preliminaries}\label{sec:1}

Let $X=[n]=\{1,\ldots,n\}$, and let $\Lcal(X)$ be the set of linear orders on $X$. Orders are written from most to least preferred: $123$ means $1\succ2\succ3$. Write $e=12\cdots n$ and $\bar e=n\cdots21$. Increasing relabelling identifies the same constructions on any finite ordered alphabet.

Throughout, $n$ denotes the number of alternatives in the domain under consideration. A one-alternative enlargement has $n+1$ alternatives; when a reduced alphabet is considered alongside the original one, its size is denoted by $n'\leq n$. We reserve $N=\binom n2$ for the number of pair crossings and $r$ for the number of constant runs in a GF condition sequence. For another ordered alphabet $Y$, write $e_Y,\bar e_Y$ for its increasing and decreasing orders.

A \emph{domain} is a subset $D\subseteq\Lcal(X)$. It is a \emph{Condorcet domain} if every odd-size profile of orders in $D$ has a transitive majority relation. It is \emph{maximal} if no proper superset on the same alternatives is a Condorcet domain, and \emph{unitary} if it contains $e$. The restriction $D|_Y$, for $Y\subseteq X$, consists of the orders obtained by deleting $X\setminus Y$ from every order in $D$.

For a triple $a<b<c$, a never condition $iNj$ means that the $i$th alternative in the natural order of the triple never occupies preference position $j$. In particular, $2N1$ says that the median $b$ is never first, and $2N3$ says that it is never last. Sen's theorem says that a domain is a Condorcet domain precisely when its restriction to every triple satisfies at least one never condition \citep{Sen1966}. A domain is \emph{peak-pit} if on every triple it satisfies a condition of the form $iN1$ or $iN3$. It has \emph{maximal width} if it contains an order and its reversal. After relabelling this pair can be taken to be $e,\bar e$; then a peak-pit condition on a triple must be $2N1$ or $2N3$.

For $A\subseteq\{2,\ldots,n-1\}$, the \emph{generalised Fishburn domain}, or \emph{GF-domain}, $D(A)$ consists of \emph{all} orders satisfying, on every triple $a<b<c$,
\[
\begin{cases}
2N1,&b\in A,\\
2N3,&b\notin A.
\end{cases}
\]
Only interior alternatives affect these conditions. We write $\tau_j\in\{2N1,2N3\}$ for the condition assigned to the median $j$. The \emph{Fishburn domain} $D_{F,n}$ has $\tau_j=2N1$ for even $j$ and $\tau_j=2N3$ for odd $j$; write $D_F$ when $n$ is fixed. Reversing every preference order interchanges $2N1$ and $2N3$; throughout, both alternating conventions are regarded as Fishburn domains. The cases $A=\varnothing$ and $A=\{2,\ldots,n-1\}$ are the single-peaked and single-dipped domains, respectively \citep{karpov2023GF,Slinko2024}.

Relabelling alternatives defines domain isomorphism. The \emph{flip} of a domain consists of the reversals of all its preference orders. The fixed-axis reversal of labels is $j\mapsto n+1-j$. These two involutions preserve the pair $\{e,\bar e\}$ and the path counts studied below; applying either to an antipodal path also requires reversing its temporal direction. Our enumeration of GF-domains counts actual domains on the fixed labelled axis $1<\cdots<n$, rather than classes under these operations.

An inversion of an order $P$ is a pair $(a,b)$ with $a<b$ such that $b$ precedes $a$ in $P$. Write $\Inv(P)$ for its inversion set and put
\[
P\leq Q\quad\Longleftrightarrow\quad\Inv(P)\subseteq\Inv(Q).
\]
This is the weak Bruhat order. The adjacent-swap graph of $D$ has vertex set $D$ and an edge when two orders differ by swapping neighbours. Orient an edge upwards when the swap adds an inversion. The degree $\deg_D(P)$ is the degree in the undirected adjacent-swap graph.

An \emph{antipodal path} in $D$ is a path from $e$ to $\bar e$ of length
$N=\binom n2$. Every such path is shortest and inversion-increasing: each of its $N$ steps must add one inversion, and each numerical pair crosses exactly once. We write $P<Q$ for a step along such a path. For example,
\[
123<132<312<321,\qquad 123<213<231<321
\]
are the two antipodal paths on three alternatives.

Paths are \emph{internally vertex-disjoint} if they share only their endpoints. Let $\kappa_D(e,\bar e)$ be the maximum size of such an antipodal path family, and let $\lambda_D(e,\bar e)$ be the analogous maximum for edge-disjoint antipodal paths. Either quantity is zero when no antipodal path exists. These definitions concern shortest paths throughout.

For inclusion-maximal peak-pit domains, maximal width also guarantees an antipodal path: the tiling representation provides an inversion-increasing chain between the reversed endpoints \citep{DKK:2012}. Inclusion-maximality is essential to this implication; for $n\geq3$, the subdomain $\{e,\bar e\}$ has maximal width but no adjacent-swap path between its two orders. Nor does maximal width imply the peak-pit property, even for inclusion-maximal Condorcet domains: symmetric maximal domains provide counterexamples \citep{DanilovKoshevoy2013,KarpovSlinkoSymmetric2023}. The expression \emph{maximal width} should not be confused with the \emph{width of a poset}, which is the cardinality of a maximum antichain.

\subsection{Crossing events}

The crossing of labels $a<b$ is the step that changes their relative order from $ab$ to $ba$. Thus an antipodal path determines a list of the $N$ unordered pairs, each appearing once. We recall the standard admissible-order criterion, expressed here in the language of median never conditions \citep[Sections~2--3]{GR:2008}. The associated full-solution domain $D_\rho$ is the casting domain described by \citet[Proposition~1]{DKK:2012}. We include the short crossing-event proof for completeness.

\Needspace{12\baselineskip}
\begin{lemma}[Crossing criterion]\label{lem:crossing-criterion}
Assign a condition $\rho(a,b,c)\in\{2N1,2N3\}$ to every triple $a<b<c$, and let $D_\rho$ be the set of all orders satisfying these conditions. A list containing each pair $(a,b)$, $a<b$, exactly once is the crossing list of an antipodal path in $D_\rho$ if and only if its restriction to every triple is
\[
\begin{array}{ll}
(b,c),(a,c),(a,b),&\rho(a,b,c)=2N1,\\
(a,b),(a,c),(b,c),&\rho(a,b,c)=2N3.
\end{array}
\]
When such a path exists, the list determines it uniquely.
\end{lemma}
\begin{proof}
Projecting an antipodal path onto $a<b<c$ and suppressing repetitions gives a three-swap reversal path. The only possibilities are
\[
abc<acb<cab<cba,\qquad abc<bac<bca<cba.
\]
They satisfy $2N1$ and $2N3$, respectively, and their crossing lists are those displayed above. This proves necessity.

Conversely, take any prefix $J$ of a list with the stated property. For each $a<b$, put $b$ before $a$ if $(a,b)\in J$, and $a$ before $b$ otherwise. On any triple these comparisons form an initial segment of its prescribed crossing chain, and hence one of its four permitted linear orders. The resulting tournament has no directed triangle. It is therefore transitive: a shortest directed cycle of length greater than three would be shortened by either orientation of a chord. Thus the comparisons determine a unique linear order in $D_\rho$.

Consecutive prefixes change exactly one comparison. In two linear orders differing in only the comparison of $a,b$, these alternatives must be adjacent, since an alternative between them would force another comparison to change. Each new event therefore gives an adjacent swap adding one inversion. The empty and full prefixes give $e$ and $\bar e$, respectively, proving sufficiency and uniqueness.
\end{proof}

\subsection{GF-domains and type-\texorpdfstring{$A$}{A} Cambrian domains}
\label{subsec:gf-cambrian}

We record the correspondence with Cambrian domains, including its orientation
convention, to distinguish known cardinality results from the path-packing
results below. The identification is also stated explicitly by
\citet[Chapter~5]{PuppeSlinko2026}; the proof below fixes our convention.
In the symmetric group on $[n]$, let $s_i=(i,i+1)$; right
multiplication by $s_i$ swaps the entries in positions $i,i+1$. Its type-$A_{n-1}$
Coxeter diagram is the path $s_1-\cdots-s_{n-1}$. A \emph{Coxeter element} is a
product of all these generators, each used once. It orients each diagram edge
from the generator occurring earlier to the one occurring later.

Fix a word for a Coxeter element $c$. Its \emph{$c$-sorting word for $\bar e$}
is the reduced expression for $\bar e$ obtained by taking the lexicographically
first sequence of positions in the infinite word $ccc\cdots$ that gives a
reduced expression for $\bar e$. A permutation is a \emph{$c$-singleton} if it
is a prefix product of a word obtained from this sorting word by interchanging
adjacent commuting generators. Equivalently, its class in the $c$-Cambrian
congruence of weak order consists of one element
\citep{Reading2006,LabbeLange2020}. This definition is independent of the chosen
word for $c$. The set of $c$-singletons is the corresponding \emph{Cambrian
acyclic domain}.

\begin{proposition}[Type-$A$ identification]\label{prop:gf-cambrian}
For $n\geq2$ and $A\subseteq\{2,\ldots,n-1\}$, orient the Coxeter diagram by
\[
 s_b\longrightarrow s_{b-1}\quad\Longleftrightarrow\quad b\in A,
 \qquad 2\leq b\leq n-1,
\]
and let $c_A$ be the product of its generators in any topological order.
Then $D(A)$ is exactly the set of $c_A$-singletons. In particular, the
type-$A$ Cambrian acyclic domains are precisely the GF-domains. There are
$2^{n-2}$ distinct GF-domains on the fixed labelled axis.
\end{proposition}
\begin{proof}
Topological orders differ by interchanging incomparable generators, which
commute, so $c_A$ is well defined. Conversely, each Coxeter element determines
one such orientation. Reading's characterization of the lower and upper
elements of a Cambrian congruence class
\citep[Proposition~5.7 and Section~6]{Reading2006} says that a permutation is
both endpoints, hence a singleton, exactly when its triple restrictions avoid
the following orders:
\[
\begin{array}{c|c|c}
\text{edge direction}&\text{forbidden orders on }a<b<c&\text{never condition}\\
\hline
s_b\longrightarrow s_{b-1}&bac,\ bca&2N1\\
s_{b-1}\longrightarrow s_b&acb,\ cab&2N3.
\end{array}
\]
These are exactly the defining conditions of $D(A)$, proving equality of
the order sets, with no relabelling or reversal needed.

The prefixes of the sorting word form an antipodal path in the singleton
domain. Its restriction to each triple visits all four orders allowed by the
assigned condition. Thus two different assignments give different domains:
at a median where they differ, one permits a triple order prohibited by the
other. This also proves the asserted count.
\end{proof}

\begin{corollary}[Cardinality maximality within the GF family]
\label{cor:gf-cardinality-maximum}
Let $F_n=|D_{F,n}|$. For every $n\geq3$ and every
$A\subseteq\{2,\ldots,n-1\}$,
\[
 |D(A)|\leq F_n,
\]
with equality if and only if the median conditions alternate. Moreover,
\begin{equation}\label{eq:fishburn-size-equivalent}
 F_n\sim n2^{n-3}\qquad(n\longrightarrow\infty).
\end{equation}
\end{corollary}
\begin{proof}
The cardinality theorem of \citet{LabbeLange2020} characterizes the maximizing
Cambrian acyclic domains by bipartite Coxeter orientations: every diagram
vertex is a source or a sink. On a path these are exactly the alternating
orientations. Proposition~\ref{prop:gf-cambrian} translates them into the two
Fishburn condition sequences. The asymptotic equivalent follows from the
Fishburn cardinality formula of \citet{GR:2008}.
\end{proof}

This is a cardinality statement within the GF family; it does not assert
cardinality maximality among all peak-pit domains.

\subsection{Square permutations and average cardinality}
\label{subsec:gf-average}

We use the square permutations introduced by
\citet[Section~5]{MansourSeverini2007}, in their equivalent record
formulation \citep[Section~2.1]{Duchi2019}. Here is an explicit
definition. For a permutation $P=p_1\cdots p_n$, put
$L_i=\{p_1,\ldots,p_i\}$ and $R_i=\{p_i,\ldots,p_n\}$.
The permutation is \emph{square} if, for every $1\leq i\leq n$,
\[
p_i\in\{\min L_i,\ \max L_i,\ \min R_i,\ \max R_i\}.
\]
In other words, every entry is a new minimum or maximum when the
permutation is read from at least one of its two ends. These four
possibilities are called left-to-right minimum, left-to-right maximum,
right-to-left minimum, and right-to-left maximum, respectively.
In the plot $\{(i,p_i):1\leq i\leq n\}$, this says that every point
has at least one empty open axis-aligned quadrant with that point as vertex.

For example, $25314$ is not square: the entry $3$ has both a smaller and a larger entry before it ($2,5$), and also after it ($1,4$). A permutation \emph{avoids} a pattern if no subsequence has that relative order. Square permutations are precisely those avoiding all sixteen patterns below \citep[Section~2.1]{Duchi2019}:
\[
\begin{array}{rrrr}
14325,&14352,&15324,&15342,\\
24315,&24351,&25314,&25341,\\
41325,&41352,&42315,&42351,\\
51324,&51342,&52314,&52341
\end{array}
\]
Write $\mathcal Q_n$ for the set of square permutations on $[n]$ and $Q_n=|\mathcal Q_n|$.

\begin{proposition}[The square-permutation union]\label{prop:gf-square-union}
For $n\geq2$,
\[
 \bigcup_{A\subseteq\{2,\ldots,n-1\}}D(A)=\mathcal Q_n.
\]
For $n\geq3$ its cardinality is
\begin{equation}\label{eq:square-permutation-count}
 Q_n=(n+2)2^{2n-5}
       -4(2n-5)\binom{2n-6}{n-3},
 \qquad Q_n\sim n2^{2n-5}.
\end{equation}
The remaining case is $Q_2=2$.
\end{proposition}
\begin{proof}
Fix an order and an interior label $b$. The condition $2N1$ holds on every
triple with median $b$ if and only if the entries following $b$ do not include
both a smaller and a larger label. Equivalently, $b$ is a right-to-left minimum
or maximum. Similarly, $2N3$ holds at $b$ if and only if $b$ is a left-to-right
minimum or maximum. Consequently, at least one condition can be assigned at
each interior label exactly when all these labels are records. The labels
$1,n$ are automatically records, and the choices at different medians are
independent. This proves both inclusions. Formula~\eqref{eq:square-permutation-count}
is the square-permutation enumeration of
\citet[Theorem~5.1]{MansourSeverini2007}; its
asymptotic equivalent follows from the central-binomial estimate.
\end{proof}

The union counts each order only once. To average domain cardinalities, we
must instead count every compatible choice of median conditions.

\begin{proposition}[Exact average cardinality]\label{prop:gf-average-cardinality}
Choose $A\subseteq\{2,\ldots,n-1\}$ uniformly, and let
$\mu_n=\mathbb E|D(A)|$. For $n\geq2$,
\begin{equation}\label{eq:gf-exact-average}
 \mu_n=(n+4)2^{n-3}
       -\frac{(2n-3)}{2^{n-2}}\binom{2n-4}{n-2}.
\end{equation}
In particular,
\begin{equation}\label{eq:gf-average-asymptotic}
 \mu_n=2^{n-3}\left(n-4\sqrt{\frac n\pi}+4+O(n^{-1/2})\right)
       \sim n2^{n-3}.
\end{equation}
\end{proposition}
\begin{proof}
Call an interior label $b$ \emph{free} in an order when both median conditions
hold there. Since a smaller and a larger label exist, this means precisely
that all smaller labels precede $b$ and all larger labels follow it, or the
reverse. Call these the ascending and descending cases. If $f(P)$ is the
number of free labels of a square permutation $P$, then $P$ belongs to exactly
$2^{f(P)}$ GF-domains. Hence, writing $T_n$ for the total incidence count,
\[
 T_n:=\sum_A|D(A)|=\sum_{P\in\mathcal Q_n}2^{f(P)}.
\]
Interpret $2^{f(P)}$ as the number of subsets of free labels marked in $P$.
The empty marked subset contributes $Q_n$.

An ascending free label and a descending free label cannot coexist: they
would impose opposite comparisons on one another. Reversing the order
interchanges the two cases. It therefore suffices to count nonempty subsets
of ascending marked labels and multiply by two. With $k\geq1$ such labels,
the order has the unique decomposition
\[
 \beta_0\,b_1\,\beta_1\,b_2\cdots b_k\,\beta_k,
 \qquad b_1<\cdots<b_k.
\]
The blocks consist of the consecutive intervals of labels between successive
markers. The first and last blocks are nonempty, because only interior labels
are marked; all other blocks may be empty. Their sizes determine their value
sets. Free labels not in the marked subset remain unmarked within the blocks.

We now characterize exactly when such a reconstruction is square. In the
first block, all external entries are larger and lie to its right. Thus each
entry must be a local left-to-right minimum, left-to-right maximum, or
right-to-left minimum. In the last block the corresponding permitted records
are left-to-right maximum, right-to-left minimum, or right-to-left maximum.
For an internal block, smaller external entries occur to its left and larger
ones to its right, so the permitted records are exactly left-to-right maximum
or right-to-left minimum. The latter condition is equivalent to avoiding
$321$: its failure means that an entry has both an earlier larger entry and
a later smaller entry. These local conditions are also sufficient, since
every listed record remains a record in the whole permutation and each
marker is itself a record.

The first-block condition is equivalent to avoiding
$1432,2431,4132,4231$. Indeed, failure requires two earlier entries, one smaller and one
larger, and a later smaller entry; these witnesses have exactly the four
listed patterns. Conversely, each such pattern witnesses failure. Reversal
of positions identifies this class with the permutations avoiding
$1324,1342,2314,2341$, enumerated by
\citet[Theorem~4.6 and Proposition~4.17]{Guibert1995}.
Thus the number of first blocks of size $j\geq1$ is
$\binom{2j-2}{j-1}$. See also \citet[Theorem~1]{Bruner2015} for a later
direct proof for our four-pattern basis. Reversing positions and complementing labels exchanges
the first- and last-block conditions, so their generating functions agree.
The internal blocks are counted by the Catalan numbers. Put
\[
 B(z)=\frac{z}{\sqrt{1-4z}},
 \qquad C(z)=\frac{1-\sqrt{1-4z}}{2z}.
\]
The unique marked decomposition, with no extra choice of block value sets,
therefore gives the formal power-series identity
\begin{align*}
 \sum_{n\geq2}(T_n-Q_n)z^n
 &=2\sum_{k\geq1}z^kB(z)^2C(z)^{k-1}\\
 &=\frac{2zB(z)^2}{1-zC(z)}
  =\frac{2z^3C(z)}{1-4z}\\
 &=\frac{z^2}{1-4z}-\frac{z^2}{\sqrt{1-4z}},
\end{align*}
where $1/(1-zC(z))=C(z)$. Extracting coefficients yields
\[
 T_n-Q_n=4^{n-2}-\binom{2n-4}{n-2}.
\]
Combining this with~\eqref{eq:square-permutation-count}, and using
$4(2n-5)\binom{2n-6}{n-3}=(2n-4)\binom{2n-4}{n-2}$, gives
\[
 T_n=(n+4)2^{2n-5}-(2n-3)\binom{2n-4}{n-2}
 \qquad(n\geq3).
\]
The same formula holds at $n=2$, when $T_2=2$. Division by the $2^{n-2}$
equally likely domains proves~\eqref{eq:gf-exact-average}; Stirling's estimate
gives~\eqref{eq:gf-average-asymptotic}.
\end{proof}

\paragraph{Connection with two-voter single-peakedness.}
The first-block class has a direct social-choice interpretation. Write
$\operatorname{Av}_j(\mathcal P)$ for the permutations on $[j]$ avoiding
every pattern in $\mathcal P$, and put $e_j=12\cdots j$. Then
\[
 \operatorname{Av}_j(1432,2431,4132,4231)
 =\{\beta:(e_j,\beta)\text{ is single-peaked on some common axis}\}.
\]
This is the normalized two-voter class in
\citet[Theorem~12(i) and its proof]{LacknerLackner2017}.
Indeed, fixing the first preference turns the two-voter forbidden
configurations for single-peakedness into exactly these four patterns.
Using inverse permutations to encode preferences makes no difference:
$1432$ and $4231$ are self-inverse, while $2431$ and $4132$ are inverses.
Consequently, $\beta\mapsto(e_j,\beta)$ is a bijection from our first blocks
to these normalized profiles. The axis is allowed to depend on $\beta$,
and a profile is counted once, irrespective of how many axes witness
single-peakedness. In particular, $e_j$ is a fixed \emph{preference}, not a
fixed axis; the count $\binom{2j-2}{j-1}$ is not the $2^{j-1}$ count of
preferences single-peaked on one prescribed axis.

\begin{corollary}[A typical GF-domain is near-maximum in cardinality]
\label{cor:gf-near-maximum}
For a uniformly chosen subset $A\subseteq\{2,\ldots,n-1\}$,
\[
 \frac{|D(A)|}{F_n}\longrightarrow1
 \quad\text{in probability as }n\longrightarrow\infty.
\]
More precisely, for every fixed $0<\varepsilon<1$,
\[
 \Pr\bigl(|D(A)|\leq(1-\varepsilon)F_n\bigr)
 \leq\frac{F_n-\mu_n}{\varepsilon F_n}\longrightarrow0.
\]
\end{corollary}
\begin{proof}
Corollary~\ref{cor:gf-cardinality-maximum} makes $F_n-|D(A)|$ nonnegative.
Its mean is $F_n-\mu_n$, so the displayed bound is Markov's inequality.
Equations~\eqref{eq:fishburn-size-equivalent} and~\eqref{eq:gf-average-asymptotic}
give $\mu_n/F_n\to1$.
\end{proof}

The probability here concerns actual domains on the fixed labelled axis,
not isomorphism classes. The conclusion concerns a fraction tending to one
of these domains, rather than every sequence of GF-domains.
\section{Antipodal paths in Condorcet domains}\label{sec:2}

Maximal peak-pit domains of maximal width admit antipodal paths, as follows from their tiling representation \citep{DKK:2012}. We begin with the converse implication, a consequence of \citet[Theorem~1]{Monjardet2006}; see also \citet[Theorem~4(ii)]{DKK:2012}. Its elementary proof is recalled to make the argument self-contained.

\begin{lemma}\label{lem:path-forces-peakpit}
Every Condorcet domain containing an antipodal path from $e$ to $\bar e$ is peak-pit and has maximal width.
\end{lemma}
\begin{proof}
Restrict the path to a triple $a<b<c$, suppressing repetitions. The three pair crossings give one of the chains
\[
abc<bac<bca<cba,\qquad abc<acb<cab<cba.
\]
The first four-order set has $2N3$ as its only never condition, and the second has $2N1$ as its only never condition. Since the full domain is Condorcet, its restriction must satisfy a never condition; it must therefore satisfy the same one as the path. This holds for every triple. The two endpoints give maximal width.
\end{proof}

This also explains the correspondence between antipodal paths and complete systems of median never conditions discussed by Monjardet \citep{Monjardet2006}. In particular, distinct maximal peak-pit domains of maximal width cannot share an antipodal path: on every triple a shared path fixes the same condition, whose full solution set is itself a Condorcet domain containing both.

\begin{proposition}\label{uni_bound}
Let $D$ be a peak-pit Condorcet domain containing $e$ and $\bar e$ on $n\geq3$ alternatives. Then
\[
\deg_D(e)+\deg_D(\bar e)\leq n-1,
\]
and
\begin{equation}\label{eq:degree-bound}
\kappa_D(e,\bar e)\leq\lambda_D(e,\bar e)
\leq\min\{\deg_D(e),\deg_D(\bar e)\}
\leq\left\lfloor\frac{n-1}{2}\right\rfloor.
\end{equation}
Maximality of $D$ is not needed for these inequalities.
\end{proposition}
\begin{proof}
Index neighbours of each endpoint by the swapped numerical pair $i,i+1$, for $1\leq i\leq n-1$. Let $F$ and $L$ be the indices allowed at $e$ and $\bar e$, respectively. Suppose an index belongs to both. If $i\geq2$, use the triple $i-1<i<i+1$. In $e$ with $i,i+1$ swapped, its median $i$ is last; in $\bar e$ with that pair swapped, the median is first. Thus neither $2N1$ nor $2N3$ holds on this triple. If $i=1$, the same contradiction follows from the triple $1<2<3$, whose median is first in the swapped initial endpoint and last in the swapped terminal endpoint. At $e$ and $\bar e$ the two extreme alternatives of every triple already occur both first and last, so a peak-pit condition could only be a median condition. This contradiction gives $F\cap L=\varnothing$.

Consequently $|F|+|L|\leq n-1$. Internally disjoint antipodal paths are edge-disjoint and have distinct first and last neighbours. Edge-disjoint paths also use distinct first and last edges, proving the remaining inequalities.
\end{proof}

\begin{corollary}
For every Condorcet domain containing an order and its reversal on $n\geq3$ alternatives, the maximum number of internally vertex-disjoint antipodal paths between that pair is at most $\lfloor(n-1)/2\rfloor$.
\end{corollary}
\begin{proof}
Relabel the reversed pair as $e,\bar e$. If no antipodal path exists, the invariant is zero. Otherwise Lemma~\ref{lem:path-forces-peakpit} makes the domain peak-pit, and Proposition~\ref{uni_bound} applies.
\end{proof}

\subsection{A bottleneck outside the GF family}

The endpoint bound need not be attained by a general peak-pit domain. For example, the domain
\[
\begin{aligned}
D=\{&12345,12435,21345,21435,24135,24315,24351,24531,\\
&42135,42315,42351,42531,45231,45321,54231,54321\}
\end{aligned}
\]
satisfies $2N1$ on $\{1,3,4\}$, $\{2,3,4\}$, and $\{2,3,5\}$, and $2N3$ on every other triple. It is therefore a peak-pit Condorcet domain. It has $\deg_D(e)=\deg_D(\bar e)=2$ but $\kappa_D(e,\bar e)=\lambda_D(e,\bar e)=1$. Indeed, its only orders of inversion ranks $2$ and $3$ are $21435$ and $24135$, respectively, so every antipodal path uses the edge $21435<24135$. One such path is
\[
\begin{aligned}
12345&<12435<21435<24135<24315<24351\\
&<24531<42531<45231<45321<54321.
\end{aligned}
\]
This example is not a GF-domain: median $3$ has condition $2N1$ on $\{1,3,4\}$ but $2N3$ on $\{1,3,5\}$. The GF theorem below identifies a family for which the endpoint bound is always attained.
\section{Antipodal paths in GF-domains}\label{sec:3}

Throughout this section, $n\geq3$ and $D=D(A)$ is the GF-domain on
$X=[n]$. Only $A\cap\{2,\ldots,n-1\}$ affects $D$: the two extreme
alternatives are never medians of triples. Let $\tau_j=2N1$ when
$j\in A$ and $\tau_j=2N3$ when $j\notin A$, for $2\leq j\leq n-1$.
A \emph{constant run} is a maximal consecutive block of equal conditions
in the word $\tau_2\cdots\tau_{n-1}$. Denote its number of constant runs
by $r$. We first calculate the endpoint degrees, then construct enough
internally vertex-disjoint antipodal paths to attain their minimum.

\begin{lemma}[Endpoint degrees]\label{lem:endpoint-degrees}
For a GF-domain $D=D(A)$,
\begin{align}
\deg_D(e)
 &=\bigl|\{i\in\{2,\ldots,n-2\}:i\in A,\ i+1\notin A\}\bigr|
   +\mathbf{1}_{2\notin A}+\mathbf{1}_{n-1\in A},\label{eq:degree-increasing}\\
\deg_D(\bar e)
 &=\bigl|\{i\in\{2,\ldots,n-2\}:i\notin A,\ i+1\in A\}\bigr|
   +\mathbf{1}_{2\in A}+\mathbf{1}_{n-1\notin A}.\label{eq:degree-decreasing}
\end{align}
Here $\mathbf{1}_E$ is $1$ when $E$ holds and $0$ otherwise, and an empty
index set contributes zero. Consequently,
\begin{equation}\label{eq:runs}
\deg_D(e)+\deg_D(\bar e)=r+1,
\qquad
\min\{\deg_D(e),\deg_D(\bar e)\}
 =\left\lfloor\frac{r+1}{2}\right\rfloor
 =\left\lceil\frac r2\right\rceil.
\end{equation}
\end{lemma}

\begin{proof}
Swapping $i,i+1$ in $e$, for $2\leq i\leq n-2$, changes only triples
containing both alternatives. On a triple $x<i<i+1$, the median $i$
becomes bottom, so its condition must be $2N1$. On a triple
$i<i+1<y$, the median $i+1$ becomes top, so its condition must be
$2N3$. These requirements are also sufficient. The boundary swap
$1,2$ requires $2\notin A$, and the boundary swap $n-1,n$ requires
$n-1\in A$. This proves \eqref{eq:degree-increasing}.
Reversing every order interchanges $2N1$ and $2N3$ and proves
\eqref{eq:degree-decreasing}.

Every change of condition contributes one to the sum of the degrees,
and each boundary contributes one. Thus the sum is $(r-1)+2=r+1$.
The two kinds of changes alternate. If $r$ is odd, the first and last
conditions agree and both degrees equal $(r+1)/2$. If $r$ is even,
the first and last conditions differ and the two degrees are $r/2$
and $r/2+1$, in some order. This proves \eqref{eq:runs}.
\end{proof}

\subsection{Lifting paths by duplicating an alternative}

The following construction makes precise the insertion of a close pair.
The two copies are adjacent at the boundaries of each simulated old
swap, and have just one alternative between them at an intermediate
vertex. No additional path is needed in this step.

\begin{lemma}[Duplicating an interior alternative]\label{lem:duplicate}
Let $c$ be an interior alternative of a GF-domain on an ordered alphabet
$X$, where $|X|=n\geq3$. Replace $c$ by two consecutive alternatives
$a<b$, both carrying the same median condition as $c$, and inherit all
other conditions. Every family of $k$ internally vertex-disjoint
antipodal paths on $X$ lifts to such a family in the enlarged GF-domain.
\end{lemma}

\begin{proof}
We prove the case in which $c$ has condition $2N3$, that is,
$c\notin A$. The case $2N1$ follows by reversing every order and
reversing the temporal order of each path, both before and after the
construction. This transformation interchanges $2N1$ and $2N3$ and
preserves the direction from the increasing order to the decreasing
order.

\emph{The turn at the top.}
Fix an old antipodal path. Every pair crosses exactly once.
For $x<c<y$, condition $2N3$ forces the projected crossing sequence
to be
\begin{equation}\label{eq:2n3-crossings}
 (x,c),\quad(x,y),\quad(c,y).
\end{equation}
Hence every crossing of $c$ with a smaller alternative precedes every
crossing of $c$ with a larger alternative. Immediately after the last
crossing of the former kind, $c$ is ahead of every other alternative.
This is the first vertex at which $c$ is top. Both kinds of crossings
occur because $c$ is interior, so this vertex is neither endpoint.

\emph{The lift.}
Start with the consecutive block $ab$ in place of $c$, and preserve
every old swap not involving $c$. Before the turn, replace the crossing
with $x<c$ by
\begin{equation}\label{eq:duplicate-before}
 xab\longrightarrow axb\longrightarrow abx.
\end{equation}
At the selected top vertex, swap the leading block $ab$ to $ba$.
After the turn, replace the crossing with $y>c$ by
\begin{equation}\label{eq:duplicate-after}
 bay\longrightarrow bya\longrightarrow yba.
\end{equation}
Each displayed window has the unchanged prefix and suffix of the old
swap. Every arrow is therefore an adjacent swap adding one inversion.

\emph{Membership in the enlarged domain.}
Define two projections $\pi_a,\pi_b$ to $X$: $\pi_a$ retains $a$, deletes $b$, and renames $a$
as $c$; $\pi_b$ retains $b$, deletes $a$, and renames $b$ as $c$. At every lifted vertex,
both projections are vertices of the old path. During a two-swap window
they are either the old edge's endpoints or the same endpoint; at the
block swap they coincide. Thus every triple containing at most one
copy obeys its inherited condition.

For $x<a<b$, the crossings occur in the order
$(x,a),(x,b),(a,b)$, which is precisely the permitted chain for the
$2N3$ median $a$. For $a<b<y$, they occur in the order
$(a,b),(a,y),(b,y)$, the permitted chain for the $2N3$ median $b$.
These account for all remaining triples. Every lifted vertex belongs
to the enlarged GF-domain.

Every old pair not involving $c$ crosses once; each crossing involving
$c$ is replaced by the corresponding two copy crossings; and $a,b$
cross once. The number of swaps is
\[
 \binom n2+(n-1)+1=\binom{n+1}{2}.
\]
The endpoints are the full increasing and decreasing orders, so the
lift is an antipodal path.

\emph{Disjointness, including the endpoint fibres.}
Suppose that lifts of two distinct old paths share a vertex $w$.
Both $\pi_a(w)$ and $\pi_b(w)$ belong to both old paths. Each projection must
therefore be either $e_X$ or $\bar e_X$. Choose unchanged alternatives
$x<c<y$. The two projections agree on the relative order of $x,y$,
so they cannot be opposite endpoints.

If both projections are increasing, every comparison in $w$ is
increasing except possibly that between $a,b$. Thus $w$ is the
increasing endpoint or that endpoint with $a,b$ exchanged. The second
possibility restricts to $xba$ on $x<a<b$, putting its median $a$
bottom and violating $2N3$. If both projections are decreasing, the
only alternative to the decreasing endpoint is that endpoint with
$a,b$ exchanged back. Its restriction to $a<b<y$ is $yab$, putting
median $b$ bottom and again violating $2N3$. Therefore two lifted
paths share only their endpoints.
\end{proof}

\begin{remark}
For condition $2N1$, the corresponding turn occurs at the bottom.
Before that turn, the windows are
$aby\longrightarrow ayb\longrightarrow yab$ for $y>b$;
after switching $ab$ to $ba$, they are
$xba\longrightarrow bxa\longrightarrow bax$ for $x<a$.
In particular, the top turn belongs to $2N3$ and the bottom turn to
$2N1$.
\end{remark}

\begin{lemma}[Adding a largest alternative]\label{lem:boundary}
Let $c$ be the largest alternative of a GF-domain on $n\geq3$
alternatives. Replace $c$ by the two largest alternatives $a<b$,
assign either $2N1$ or $2N3$ to the newly interior alternative $a$, and inherit all
other conditions. Every family of $k$ internally vertex-disjoint
antipodal paths lifts to such a family in the enlarged GF-domain.
\end{lemma}

\begin{proof}
First suppose that the new condition is $2N3$. Use the construction of Lemma~\ref{lem:duplicate}.
The old largest alternative $c$ crosses only smaller alternatives,
so it reaches the top immediately after its last crossing. Expand
each such crossing by \eqref{eq:duplicate-before}, switch $ab$ to
$ba$ when $c$ first reaches the top, and perform all other old swaps
unchanged. The membership and length arguments still apply: the
only triples containing both copies are $x<a<b$, and their median
$a$ satisfies $2N3$.

For disjointness, use the same projections $\pi_a,\pi_b$. If two lifts share
a vertex, both projections are old endpoints. There are at least two
unchanged alternatives, and their comparison shows that the
projections cannot be opposite endpoints. If both are increasing,
the $2N3$ condition on $x<a<b$ again excludes the increasing endpoint
with its copies exchanged.

If both projections are decreasing, there is one possible vertex
besides the enlarged decreasing endpoint: the order consisting of
$ab$ followed by all unchanged alternatives in decreasing order.
This vertex can occur in a lift only immediately before the block
switch, with the old path already at $\bar e_X$. Therefore the old
largest alternative must first reach the top on the last edge of
that path. There is exactly one possible last edge involving $c$:
its predecessor is obtained from $\bar e_X$ by exchanging its first
two alternatives. At most one old path in an internally disjoint
family uses this predecessor. Hence the exceptional vertex occurs
in at most one lift, proving the assertion for $2N3$.

For $2N1$, flip the old domain and reverse the temporal direction of each old path. Apply the proved $2N3$ construction, then flip the enlarged domain and reverse the paths back. All inherited conditions and the new condition are thereby restored to their required values. These operations preserve adjacency, path length, and internal disjointness. In the original path, this construction switches the copies at the last vertex where $c$ is bottom, immediately before its first crossing; this need not be the initial vertex.
\end{proof}

\subsection{A constructive proof for Fishburn domains}

The equality proved in this subsection is the Fishburn-domain
interpretation of Silver's bipartite Cambrian chain-packing theorem
\citep[Theorem~5.16 and Section~5.2]{SilverThesis}.
We give a self-contained crossing-event version of the cyclic
reordering and boundary-commutation construction, with separate small
cases and a boundary lift for even $n$, to supply the base case for
the general GF theorem.

We use the convention that an even interior alternative has condition
$2N1$ and an odd interior alternative has condition $2N3$.
Reversing every order, and then the direction of each path, gives the
same result for the opposite alternating convention.

\begin{theorem}[Fishburn domains attain the bound]\label{thm:fishburn}
For a Fishburn domain $D_F$ on $n\geq3$ alternatives,
\[
 \kappa_{D_F}(e,\bar e)=\left\lfloor\frac{n-1}{2}\right\rfloor.
\]
\end{theorem}

\begin{proof}
The condition word has $r=n-2$ constant runs, so
Lemma~\ref{lem:endpoint-degrees} gives the stated upper bound.
We construct a family attaining it.

\emph{A fixed sequence of rounds.}
Start with $12\cdots n$ and perform $n$ rounds, numbered
$0,\ldots,n-1$. In even rounds, swap position pairs
$(2,3),(4,5),\ldots$; in odd rounds, swap
$(1,2),(3,4),\ldots$, omitting pairs beyond position $n$.
All swaps within a round have disjoint supports.

If $n=2k+1$, every round contains $k$ swaps, for a total of $(2k+1)k=\binom n2$. If $n=2k$, the $k$ even rounds contain $k-1$ swaps each and the $k$ odd rounds contain $k$ each, for a total of $k(k-1)+k^2=\binom n2$.

An initially even label moves towards the bottom, pauses for one
round at the boundary, and then moves towards the top. An initially
odd label moves towards the top, pauses once, and then moves towards
the bottom. More explicitly, after $t$ completed rounds, the position
of label $a$ is
\begin{equation}\label{eq:network-position}
 p_t(a)=
 \begin{cases}
  \min\{a+t,\,2n+1-a-t\},&a\text{ even},\\
  \max\{a-t,\,t+1-a\},&a\text{ odd},
 \end{cases}
 \qquad 0\leq t\leq n.
\end{equation}
Indeed, at the start of round $t$, a label in position $p$ moves one place down when $p+t$ is even and $p<n$, and one place up when $p+t$ is odd and $p>1$; otherwise it stays at the boundary. This update verifies the formula by induction on $t$. At $t=n$ it gives $p_n(a)=n+1-a$.
The rounds contain exactly $\binom n2$ swaps altogether, and their
result is reversal. Consequently every swap adds one inversion and
each pair of labels crosses once.

Since every swap adds an inversion, a label crosses a larger label only while moving down, and a smaller label only while moving up. An interior label has exactly one change of direction. Hence an even median $b$ crosses every larger alternative before every smaller alternative; an odd median does the reverse. Projecting onto a triple leaves one of the two three-swap reversal paths from Lemma~\ref{lem:crossing-criterion}, so the crossing order on $a<b<c$ is
\[
 \begin{array}{ll}
 (b,c),(a,c),(a,b),& b\text{ even},\\
 (a,b),(a,c),(b,c),& b\text{ odd}.
 \end{array}
\]
These are exactly the four-order chains permitted by $2N1$ and
$2N3$, respectively. Thus the sequence gives an antipodal path in
$D_F$.

We shall reorder this sequence by commuting consecutive swaps whose
position pairs are disjoint. Such an exchange preserves the label
pair attached to each swap. It also preserves the order of all
crossings visible on any triple, since a triple cannot contain both
disjoint label pairs. Thus it preserves the endpoint, reducedness,
and membership of every intermediate order in $D_F$.

\emph{Odd $n=2k+1$ with $k\geq3$.}
Each round now contains exactly $k$ swaps. Write $v_{t,j}$ for the
event in row $t$ and column $j$, where $0\leq t<n$ and $0\leq j<k$.
Its left position is $2j+2$ for even $t$ and $2j+1$ for odd $t$.
For each $\ell\in\{0,\ldots,k-1\}$ define
\[
 s_t(\ell)=\ell+\left\lceil\frac t2\right\rceil\pmod k,
 \qquad
 w_{t,j}^{(\ell)}=v_{t,\,(s_t(\ell)+j)\bmod k}
 \quad(0\leq j<k).
\]
First list the rows in increasing order, reading row $t$ in the
cyclic order $w_{t,0}^{(\ell)},\ldots,w_{t,k-1}^{(\ell)}$.
At every row boundary, exchange the last event of the earlier row
with the first event of the next row. Equivalently, suppressing
the superscript $\ell$, the resulting list is
\begin{equation}\label{eq:cyclic-event-list}
\begin{gathered}
 w_{0,0},\ldots,w_{0,k-2};\\
 w_{t,0},\ w_{t-1,k-1},\ w_{t,1},\ldots,w_{t,k-2}
       \quad\text{for }t=1,\ldots,n-1;\\
 w_{n-1,k-1}.
\end{gathered}
\end{equation}
Here semicolons only separate consecutive parts of the same list.

Reordering a row commutes disjoint swaps. The boundary exchanges do
so as well. Indeed, the starting column advances by one modulo $k$
from an even row to the next row and stays the same from an odd row
to the next row. Put $s=s_t(\ell)$. The last column of row $t$ is $s-1$ modulo $k$. At an even-to-odd boundary the next first column is $s+1$ modulo $k$, while at an odd-to-even boundary it is $s$. Substituting their left positions $2j+2$ and $2j+1$, including the wraparound cases $s=0$ and $s=k-1$, gives an absolute difference of $3$ or $2k-3$, which is at least $3$.
Their supports are therefore disjoint. The boundary exchanges act
on disjoint pairs of list positions, so all of them can be performed.
The preceding commutation observation proves that each resulting
list defines an antipodal path in $D_F$.

It remains to prove that the $k$ paths are internally disjoint.
Each event retains its original label pair, and these pairs bijectively
label the $\binom n2$ events. A prefix therefore determines precisely
the inversion set consisting of its events. Two prefixes represent
the same order if and only if their event sets agree.

At a prefix length $tk+h$, where $0\leq t<n$ and
$1\leq h\leq k-1$, the event set consists of all earlier rows and
the proper nonempty cyclic interval
\[
 \{w_{t,0}^{(\ell)},\ldots,w_{t,h-1}^{(\ell)}\}
\]
in row $t$. A nonempty proper interval in an oriented cycle has a unique element whose cyclic predecessor lies outside it. Its set of elements therefore determines its starting column. These intervals are distinct for distinct values of $\ell$. At a prefix length $tk$, where $1\leq t<n$, the set contains
all rows before $t-1$, all of row $t-1$ except its last cyclic event,
and the first cyclic event of row $t$. The omitted event, as well
as the newly included singleton, differs for distinct $\ell$.
Thus all $k$ paths have different vertices at every proper nonzero
prefix length. Vertices at unequal prefix lengths have unequal
inversion numbers. The paths are internally vertex-disjoint.

\emph{The small odd cases.}
For $n=3$, the fixed sequence gives the required single path.
For $n=5$, the following two paths suffice:
\begin{align*}
12345&<13245<31245<31254<31524<35124\\
     &<53124<53142<53412<54312<54321,\\[1mm]
12345&<12354<13254<13524<13542<31542\\
     &<35142<35412<35421<53421<54321.
\end{align*}
Each arrow adds one inversion by an adjacent swap. Direct restriction
to each triple verifies the Fishburn conditions, and the displayed
interior vertices are distinct.

\emph{Even $n=2k+2$.}
Start with the $k$ constructed paths on $n-1=2k+1$ alternatives.
Apply Lemma~\ref{lem:boundary}, retaining $a=n-1$ and inserting
$b=n$. Since $n-1$ is odd, the required new interior condition
$2N3$ is exactly its Fishburn condition; all other conditions remain
unchanged. The lemma gives $k$ internally vertex-disjoint antipodal
paths on $n$ alternatives. This includes $n=4$ and completes the proof.
\end{proof}

\paragraph{Example ($n=7$).}
Here $k=3$. The first round has label pairs $(2,3),(4,5),(6,7)$, and the second has $(1,3),(2,5),(4,7)$. The first four events of the three constructed paths are
\[
\begin{array}{c|cccc}
\ell&\text{event }1&\text{event }2&\text{event }3&\text{event }4\\\hline
0&(2,3)&(4,5)&(2,5)&(6,7)\\
1&(4,5)&(6,7)&(4,7)&(2,3)\\
2&(6,7)&(2,3)&(1,3)&(4,5).
\end{array}
\]
Without the boundary exchange, the three paths would meet after completing the first round. Instead, event $3$ comes from the second round and event $4$ completes the first. The three inversion sets at time $3$ are therefore distinct. The same exchange removes the common vertex at every later round boundary.

\subsection{The general theorem and its consequences}

\begin{theorem}[Endpoint-degree equality for GF-domains]\label{thm:gf}
For every GF-domain $D$ on $n\geq3$ alternatives whose interior
condition word has $r$ constant runs,
\begin{equation}\label{eq:gf-theorem}
 \kappa_D(e,\bar e)=\lambda_D(e,\bar e)
 =\min\{\deg_D(e),\deg_D(\bar e)\}
 =\left\lceil\frac r2\right\rceil.
\end{equation}
\end{theorem}

\begin{proof}
Keep one interior alternative from each constant run and retain the
original smallest and largest alternatives. The reduced alphabet has
$n'=r+2\leq n$ alternatives. Define its GF-domain using the inherited conditions.
Its interior word alternates, so after increasing relabelling it is
a Fishburn domain or its flip. By Theorem~\ref{thm:fishburn}, it has
\[
 \left\lfloor\frac{n'-1}{2}\right\rfloor
 =\left\lceil\frac r2\right\rceil
\]
internally vertex-disjoint antipodal paths.

For precision, choose the smallest interior alternative in each run
as its representative, and reinsert the deleted alternatives in
increasing order within that run. Each insertion duplicates the
current last member of the run into two consecutive interior
alternatives with the same condition. Lemma~\ref{lem:duplicate}
therefore lifts the whole path family at every insertion. Once all
alternatives have been restored, the resulting domain is exactly
$D$. This proves the lower bound in \eqref{eq:gf-theorem}.

Internally disjoint antipodal paths have distinct first neighbours
and distinct last neighbours. Their number is therefore at most
the minimum endpoint degree, which equals
$\lceil r/2\rceil$ by Lemma~\ref{lem:endpoint-degrees}. Finally, $\kappa_D(e,\bar e)\leq\lambda_D(e,\bar e)\leq\min\{\deg_D(e),\deg_D(\bar e)\}$ gives the edge-disjoint equality as well.
\end{proof}

\begin{corollary}[Extremal GF-domains]\label{cor:extremal}
A GF-domain on $n\geq3$ alternatives attains
$\lfloor(n-1)/2\rfloor$ internally vertex-disjoint antipodal paths
if and only if its interior condition word satisfies the following:
\begin{enumerate}
\item If $n$ is odd, the word alternates throughout.
\item If $n$ is even, the word alternates throughout or has exactly
one equal adjacent pair of conditions.
\end{enumerate}
Thus for odd $n$ the maximizing GF-domains are precisely a Fishburn
domain and its flip. For even $n\geq4$, the additional maximizing
words have one constant run of length two and all other runs of
length one.
\end{corollary}

\begin{proof}
There are $n-2$ entries in the condition word and hence
$1\leq r\leq n-2$. For odd $n$, the equation
$\lceil r/2\rceil=(n-1)/2$ requires $r=n-2$.
For even $n$, the equation
$\lceil r/2\rceil=(n-2)/2$ requires $r=n-3$ or $r=n-2$.
These are exactly the stated possibilities.
\end{proof}

\begin{corollary}[Enumeration by the number of disjoint paths]\label{cor:enumeration}
For a fixed naturally ordered set $[n]$, where $n\geq3$, the number of GF-domains with exactly $k$ internally vertex-disjoint antipodal paths in a largest such family is
\begin{equation}\label{eq:enumeration}
 2\left[\binom{n-3}{2k-2}+\binom{n-3}{2k-1}\right]
 =2\binom{n-2}{2k-1},
 \qquad 1\leq k\leq\left\lfloor\frac{n-1}{2}\right\rfloor.
\end{equation}
We use $\binom ab=0$ for $b<0$ or $b>a$. This counts distinct GF-domains on the fixed axis, with the endpoint choices in $A$ ignored; it is not a count modulo isomorphism or flip.
\end{corollary}

\begin{proof}
A word of length $n-2$ with exactly $r$ constant runs is determined
by its first condition and the $r-1$ change locations among its
$n-3$ adjacent positions. There are
$2\binom{n-3}{r-1}$ such words. By Theorem~\ref{thm:gf}, the required
values of $r$ are $2k-1$ and $2k$. Summing and applying Pascal's
identity gives \eqref{eq:enumeration}.

To justify that distinct words give distinct domains, choose a
position $j$ where two words differ and consider the triple
$\{1,j,n\}$. Theorem~\ref{thm:gf} gives at least one antipodal path
in each domain. Projecting such a path onto this triple, and omitting
repeated projected orders, gives a three-swap path from $1jn$ to
$nj1$. Under $2N1$ its four orders are
\[
 1jn,\quad 1nj,\quad n1j,\quad nj1;
\]
under $2N3$ they are
\[
 1jn,\quad j1n,\quad jn1,\quad nj1.
\]
The first chain contains an order with $j$ bottom, and the second contains an order with $j$ top. In each case that order is forbidden by the other condition. Hence the corresponding full domains differ.
\end{proof}

\begin{corollary}[Expected maximum path-packing size]\label{cor:mean-connectivity}
Choose $A\subseteq\{2,\ldots,n-1\}$ uniformly, and let
$\rho_n=\mathbb E\kappa_{D(A)}(e,\bar e)$. For $n\geq4$,
\begin{equation}\label{eq:average-disjoint-path}
 \rho_n=\frac n4.
\end{equation}
The same expectation holds for the maximum edge-disjoint packing size.
\end{corollary}
\begin{proof}
By Corollary~\ref{cor:enumeration}, the sum of the maximum packing sizes over all GF-domains is
\[
 \sum_{k=1}^{\lfloor(n-1)/2\rfloor}2k\binom{n-2}{2k-1}
 =\sum_{\substack{0\leq j\leq n-2\\j\text{ odd}}}(j+1)\binom{n-2}{j}.
\]
For $n\geq4$, the binomial theorem and its derivative at $1$ and $-1$ give
\[
 \sum_{j\text{ odd}}\binom{n-2}{j}=2^{n-3},
 \qquad
 \sum_{j\text{ odd}}j\binom{n-2}{j}=(n-2)2^{n-4}.
\]
Their sum is $n2^{n-4}$. Dividing by the $2^{n-2}$ equally likely domains proves the formula. The edge-disjoint assertion follows from Theorem~\ref{thm:gf}.
\end{proof}

For $n=3$ the expectation is $1$, so the restriction $n\geq4$ is necessary.

\section{Total path counts}\label{sec:counting}

The maximum number of internally disjoint antipodal paths is distinct
from the total number of antipodal paths. Write $p(D)$ for the latter.  All logarithms below are natural.

We construct many paths by assigning levels to their crossing events.

\begin{lemma}[Ordering crossing events by levels]\label{lem:event-levels}
For every GF-domain on $n\geq3$ alternatives, its $\binom n2$ crossing
events can be assigned integer levels in $\{0,\ldots,2n-4\}$ so that
reading the levels in increasing order, with any ordering within each
level, produces an antipodal path in the domain. Thus there are at most
$2n-3$ occupied levels; some levels in this range may be empty.
\end{lemma}

\begin{proof}
Let $I_1$ be the interior alternatives with condition $2N1$, and let
$I_3$ be the interior alternatives with condition $2N3$. Form the lists
\[
\begin{aligned}
U&=(I_1\text{ decreasing},\ 1,\ I_3\text{ increasing}),\\
V&=(I_3\text{ increasing},\ n,\ I_1\text{ decreasing}).
\end{aligned}
\]
Both lists have length $n-1$. Let $f(a)$ be the position of $a$ in $U$
for $a<n$, and let $g(b)$ be the position of $b$ in $V$ for $b>1$,
with positions numbered from $0$ to $n-2$. Assign the crossing of
$a<b$ the level
\[
h(a,b)=f(a)+g(b)\in\{0,1,\ldots,2n-4\}.
\]

Fix $a<b<c$. If $b\in I_3$, every smaller label occurs before $b$
in $U$, and every larger label occurs after $b$ in $V$.
Thus $f(a)<f(b)$ and $g(b)<g(c)$, and hence
\[
h(a,b)<h(a,c)<h(b,c).
\]
If $b\in I_1$, every smaller label occurs after $b$ in $U$, and
every larger label occurs before $b$ in $V$. Both inequalities therefore
reverse, and hence
\[
h(b,c)<h(a,c)<h(a,b).
\]
Thus every event list ordered by increasing level induces precisely
the $2N3$ crossing chain $(a,b),(a,c),(b,c)$, or the $2N1$ crossing
chain $(b,c),(a,c),(a,b)$, on every triple.

Lemma~\ref{lem:crossing-criterion} now shows that every such event list
gives an antipodal path in the GF-domain. In particular, events at the
same level share no alternative: two events sharing an alternative
belong to a common triple, whose three levels are strictly ordered.
At the beginning of a level, any of its events can be placed first in
a valid event list. Its two alternatives must therefore already be
adjacent. The events at this level consequently swap disjoint adjacent
pairs and commute. Finally, $h$ takes values in $\{0,\ldots,2n-4\}$,
but need not take every value there; this proves the stated upper
bound on the number of occupied levels.
\end{proof}

\needspace{10\baselineskip}
\paragraph{Two examples on four alternatives.}
For the single-dipped domain, $I_1=\{2,3\}$ and $I_3=\varnothing$.
For the Fishburn domain with $I_1=\{2\}$ and $I_3=\{3\}$, the same
construction gives fewer occupied levels; see Table~\ref{tab:four-levels}.
The occupied-level sizes, in increasing level order, are respectively
$(1,1,2,1,1)$ and $(1,2,1,2)$. In the Fishburn case,
$h(3,4)=f(3)+g(4)=2+1=3$, and level $4$ is empty.

\begin{table}[htbp]
\centering
\caption{Crossing levels on four alternatives, with positions in $U$ and $V$
numbered from zero.}
\label{tab:four-levels}
\begin{tabular}{lccrrrrrr}
\toprule
Domain & $U$ & $V$ & $h(1,2)$ & $h(1,3)$ & $h(1,4)$ &
  $h(2,3)$ & $h(2,4)$ & $h(3,4)$\\
\midrule
Single-dipped & $321$ & $432$ & $4$ & $3$ & $2$ & $2$ & $1$ & $0$\\
Fishburn     & $213$ & $342$ & $3$ & $1$ & $2$ & $0$ & $1$ & $3$\\
\bottomrule
\end{tabular}
\end{table}

\begin{proposition}\label{prop:path-asymptotic}
Put $N=\binom n2$. For every GF-domain $D$ on $n\geq3$ alternatives,
\begin{equation}\label{eq:path-count-bounds}
N\log\frac{N}{2n-3}-N
\ \leq\ \log p(D)\ \leq\ N\log(n-1).
\end{equation}
Consequently, as $n\to\infty$,
\[
\log p(D)=\frac12 n^2\log n+O(n^2),
\]
where the implicit constant is independent of the condition sequence. In particular, $\log p(D)=\Theta(n^2\log n)$ uniformly over this family.
\end{proposition}

\begin{proof}
Let $L$ be the number of occupied levels in
Lemma~\ref{lem:event-levels}, so $1\leq L\leq2n-3$, and let
$b_1,\ldots,b_L$ be their positive sizes. Their sum is $N$.
Different choices of the within-level orders give different event lists
and thus different antipodal paths: a path determines which pair crosses
at each step. Hence
\[
p(D)\geq\prod_{i=1}^{L}b_i!.
\]
Using $\log(u!)\geq u\log u-u$ for integers $u\geq1$, Jensen's
inequality for the convex function $x\log x$, and $L\leq2n-3$, we obtain
\[
\log p(D)
\geq\sum_{i=1}^{L}b_i\log b_i-N
\geq N\log(N/L)-N
\geq N\log\frac{N}{2n-3}-N.
\]
Thus fewer occupied levels do not weaken the claimed lower bound.
For the upper bound, each of the $N$ steps of an antipodal path offers
at most $n-1$ adjacent-swap positions, so $p(D)\leq(n-1)^N$.
These are exactly the bounds in \eqref{eq:path-count-bounds}.
Since $N=\tfrac12n^2+O(n)$ and $N/(2n-3)\sim n/4$, both bounds have leading term $\tfrac12n^2\log n$ and error $O(n^2)$, with constants independent of the domain. This proves the uniform estimate.
\end{proof}

\section{Conclusion}\label{sec:4}

The maximum number of internally disjoint antipodal paths in a GF-domain
is determined by the constant runs of its median conditions. Fishburn
domains attain the universal bound. Almost all labelled GF-domains have
cardinality close to the family maximum, and total path counts share
the same leading logarithmic growth throughout the family.

The crossing constraints order the pair-crossing events into a poset.
Domain orders correspond to its order ideals, forming a distributive
lattice, while antipodal paths correspond to maximal chains and hence
to linear extensions. This agrees with the heap description of longest
Cambrian chains \citep[Lemma~2.25]{BanaianEtAl2026}.

In the compatible Hohlweg--Lange realisations, GF orders correspond to
vertices common to the permutahedron and the associahedron
\citep[Sections~2.3 and~3.1]{LangePilaud2018}. Antipodal paths are
the monotone edge paths between the extreme vertices that stay entirely
within this common set. In the polygon model, they are slope-increasing
diagonal-flip sequences through triangulations whose internal spines
are directed paths. Internal disjointness means that no intermediate
triangulation is shared. Monotone paths in the full associahedron may
leave the common set and are not included in our path counts.

\section*{Statements and Declarations}

\subsection*{Funding}
Bei Zhou acknowledges support from the Engineering and Physical Sciences Research Council (EPSRC).

\subsection*{Competing interests}
The authors have no competing interests to declare.

\subsection*{Data availability}
The main results are proved mathematically in the article. The finite
extremal comparison in the introduction is based on the publicly available
NumPSLA enumeration data at the repository revision cited in \citep{RoteData2025}.
The proofs of the main theorems do not depend on auxiliary computational checks.

\subsection*{Use of artificial intelligence}
OpenAI's ChatGPT/Codex was used to assist with proof development and checking,
literature searches, auxiliary computational checks, and manuscript preparation.
Responsibility for the mathematical content, references, and final wording
rests with the authors.

\end{document}